\documentclass[a4paper]{amsart}
\usepackage{hyperref}   
\usepackage{amssymb,xcolor}
\usepackage{stmaryrd} % \owedge
\usepackage{enumerate}
\newcommand{\unfoldedcomment}[7]{}
\newcommand{\foldedcomment}[7]{}

\usepackage{mathtools}  
\mathtoolsset{showonlyrefs}
\newtheorem{theorem}{Theorem}[section]
\newtheorem{corollary}[theorem]{Corollary}
\newtheorem{definition}[theorem]{Definition}
\newtheorem{remark}[theorem]{Remark}
\newtheorem{proposition}[theorem]{Proposition}
\numberwithin{equation}{section}
\numberwithin{figure}{section}
\begin{document}

\title[SPECTRAL POSITIVE MASS THEOREM]{Spectral positive mass theorem for asymptotically hyperbolic manifolds
with toroidal infinity}

\author{Xiaoxiang Chai}
\address{School of Mathematics and Statistics, Central China Normal
University, Wuhan, China}
\email{xxchai@kias.re.kr, xxchai@postech.ac.kr}

\author{Yimin Chen}
\address{School of Mathematics and Statistics, Hainan University, Haikou,
China}
\email{yiminchen@hainanu.edu.cn}

\begin{abstract}
  We show a spectral positive mass theorem for asymptotically hyperbolic
  manifolds with a toroidal infinity and a product topology in dimensions up
  to seven. The proof makes use of the toroidal structure, the construction of
  a constant spectral mean curvature foliation in the asymptotic end and a
  toroidal band rigidity.
\end{abstract}



{\maketitle}

\section{Introduction}

Given a real number \( \gamma \geqslant 0 \) and a positive function \( u \)
on a Riemannian manifold \( (M, g) \), the \text{{\itshape{spectral scalar
curvature}}} is defined to be
\begin{equation}
  - \gamma u^{- 1} \Delta_g u + \tfrac{1}{2} R_g . \label{sc}
\end{equation}
Let \( \Sigma \) be a two-sided hypersurface in \( (M, g) \). We choose the
direction of the unit normal \( \nu \) to point to the infinity, and set \( A
= \nabla \nu \) to be its second fundamental form. The spectral analog of mean
curvature compatible with \eqref{sc} is the \text{{\itshape{spectral mean
curvature}}}
\begin{equation}
  H + \gamma u^{- 1} u_{\nu} \label{smc}
\end{equation}
also known as the \text{{\itshape{weighted mean curvature}}}.

The positive mass theorem for asymptotically flat manifolds asserts that the
ADM mass is non-negative under the assumption of non-negative scalar
curvature. It is important in both geometry and physics, in particular, scalar
curvature geometry. For the hyperbolic setting, see
{\cite{wang-mass-2001,chrusciel-mass-2003}}. There are several approaches
{\cite{schoen-proof-1979}}, {\cite{witten-new-1981}},
{\cite{hirsch-spacetime-2022}} available for positive mass theorems, which
respectively used minimal surfaces, spinors and spacetime harmonic functions.

The positive mass theorem can also be formulated for the Perelman scalar
curvature, see {\cite{baldauf-spinors-2022}} and a similar spectral scalar
curvature {\cite{brendle-dimension-2026}}. The Perelman scalar curvature is a
special case of the spectral scalar curvature with \( \gamma = 2 \), which can
be seen via a suitable conformal change. Indeed, for \( f = - 2 \log u \), the
Perelman scalar curvature \( R_g + 2 \Delta_g f - \langle \nabla f, \nabla f
\rangle \) is twice the spectral scalar curvature \eqref{sc} at \( \gamma = 2
\).

We say that an \( n \)-dimensional manifold \( (M^n, g) \) is an
\text{{\itshape{asymptotically}}} \text{{\itshape{hyperbolic}}}
\text{{\itshape{manifold}}} \text{{\itshape{with}}} \text{{\itshape{a}}}
\text{{\itshape{toroidal}}} \text{{\itshape{infinity}}} of decay rate order \(
\kappa > 0 \) if it satisfies the property that outside a compact set \( K
\subset M \), there exists a diffeomorphism
\[ \psi : (1, \infty) \times \mathbb{T}^{n - 1} \longrightarrow M \setminus K
\]
such that
\begin{equation}
  \psi^{\ast} g = \mathrm{d} r^2 + e^{2 r}  (\bar{h} + e^{- \kappa r} m) + q_1
  . \label{metric decay}
\end{equation}
Here \( \kappa > 0 \), \( r \in (1, \infty) \) is the radial coordinate, \(
\bar{h} \) is a flat metric on \( \mathbb{T}^{n - 1} \), \( m \) is a smooth
symmetric \( 2 \)-tensor on \( \mathbb{T}^{n - 1} \), and \( q_1 \) is a
symmetric 2-tensor satisfying \( |q_1 |_b + | \bar{\nabla} q_1 |_b + |
\bar{\nabla}^2 q_1 |_b = o (e^{- \kappa r}) \). The symbol \( \bar{\nabla} \)
denotes the Levi-Civita connection with respect to \( b \), the norms and
covariant derivatives in \eqref{metric decay} are uniform along the torus and
are taken with respect to the reference metric \( b = \mathrm{d} r^2 + e^{2 r}
\bar{h} \). The decay estimates hold uniformly on \( \mathbb{T}^{n - 1} \).
For simplicity, we assume that the volume of \( \mathbb{T}^{n - 1} \) with
respect to the metric \( \bar{h} \) is one.

Chai-Chen-Pyo {\cite{chai-spectral-2026}} proved a spectral positive mass
theorem for an asymptotically hyperbolic manifold with toroidal infinity. The
spectral positive mass theorem additionally requires fixing a real number \( 0
\leqslant \gamma < 2 \) and the decay rate exponent \( \kappa = n +
\tfrac{\gamma}{2 - \gamma} \). \ Let \( u \) be a positive function on \( (M,
g) \) such that
\begin{equation}
  u = e^{\tfrac{1}{2 - \gamma} r} (1 + \zeta e^{- \kappa r} + q_2) \label{u
  decay}
\end{equation}
with \( \zeta \) being a smooth function on \( \mathbb{T}^{n - 1} \) and \(
q_2 \) is a smooth function in the asymptotic end with \( |q_2 |_b + |
\bar{\nabla} q_2 |_b + | \bar{\nabla}^2 q_2 |_b = o (e^{- \kappa r}) \). The
function \( \kappa (\tfrac{1}{2} \ensuremath{\operatorname{tr}}_{\bar{h}} m +
\gamma \zeta) \) defined on \( \mathbb{T}^{n - 1} \) is called the
\text{{\itshape{spectral mass aspect function}}} and the quantity defined
\begin{equation}
  E = \int_{\mathbb{T}^{n - 1}} \kappa (\tfrac{1}{2}
  \ensuremath{\operatorname{tr}}_{\bar{h}} m + \gamma \zeta) \mathrm{d}
  \bar{A} \label{mass}
\end{equation}
is called the \text{{\itshape{spectral mass}}}. Here, \( \mathrm{d} \bar{A} \)
is the area element of \( \mathbb{T}^{n - 1} \) with respect to the metric \(
\bar{h} \). The spectral mass is a generalization of the non-spectral case,
see {\cite{chrusciel-mass-2003}}). The corresponding positive mass theorem has
been proved by Chrusciel-Galloway-Nguyen-Paetz in some cases (see
{\cite[Theorem 1.1]{chrusciel-mass-2018}}), Alaee-Hung-Khuri
{\cite{alaee-positive-2022}} in three dimensions using the spacetime harmonic
function. Huang-Jang {\cite{huang-scalar-2022}} proved the rigidity statement.

Chai-Chen-Pyo {\cite{chai-spectral-2026}} used the spacetime harmonic function
for the spectral positive mass theorem, which only works in three dimensions.
In this paper, we extend the spectral positive mass theorems to dimensions up
to seven via a constant spectral mean curvature foliation and a compact
toroidal band rigidity.

We fix some conventions. Let \( M = [0, \infty) \times \mathbb{T}^{n - 1} \)
be a non-compact toroidal band equipped with a Riemannian metric \( g \) and
\( \Sigma \) be a closed hypersurface in \( M \) homologous to \( \{0\} \times
\mathbb{T}^{n - 1} \). We set the unit normal \( \nu \) of \( \Sigma \) to
point to the infinity, \( A = \nabla \nu \) to be its second fundamental form
and \( H \) to be its mean curvature.

\begin{theorem}
  \label{spectral pmt}Let \( 0 \leqslant \gamma < 2 \), \( 3 \leqslant n
  \leqslant 7 \) and \( (M^n = [0, \infty) \times \mathbb{T}^{n - 1}, g) \) be
  an \( n \)-dimensional asymptotically hyperbolic manifold with a toroidal
  infinity and \( u \) be a positive function on \( M \) with \eqref{u decay}.
  Suppose \( (M, g) \) satisfies the curvature bounds
  \begin{equation}
    - \gamma u^{- 1} \Delta_g u + \tfrac{1}{2} R_g \geqslant - \tfrac{1}{2}
    \kappa (\kappa - 1) \text{ in } M \label{spectral scalar bound}
  \end{equation}
  and
  \[ H + \gamma u^{- 1} u_{\nu} \leqslant \kappa - 1 \text{ along } \partial
     M, \]
  then \( E \geqslant 0 \). Equality occurs if and only if \( (M, g) \) is
  isometric to \( ([r_0, \infty) \times \mathbb{T}^{n - 1}, \mathrm{d} r^2 +
  e^{2 r} \bar{h}) \) and \( u \) is equal to \( e^{\tfrac{1}{2 - \gamma} r}
  \) when \( \gamma > 0 \).
\end{theorem}

\begin{remark}
  Theorem \ref{spectral pmt} can be easily extended to the topologies
  considered in {\cite[Section 3]{eichmair-initial-2021}}; this is because our
  crucial ingredient, Theorem \ref{cs} below, can also be extended to such
  topologies.
\end{remark}

Our proof of the spectral positive mass theorem relies on the spectral scalar
curvature rigidity of Chai-Sun {\cite[Theorem 1.8]{chai-rigidity-2026}} which
we state below for the range of \( \gamma \) required by Theorem \ref{spectral
pmt}.

\begin{theorem}
  \label{cs}Set \( 0 \leqslant \gamma < 2 \). If a toroidal band \( (M^n = [-
  1, + 1] \times \mathbb{T}^{n - 1}, g) \), \( 3 \leqslant n \leqslant 7 \)
  and \( u > 0 \) satisfies
  \[ - \gamma u^{- 1} \Delta_g u + \tfrac{1}{2} R_g \geqslant - \tfrac{1}{2}
     \kappa (\kappa - 1) \text{ in } M. \]
  Along the boundaries \( \partial_{\pm} M = \{\pm 1\} \times \mathbb{T}^{n -
  1} \), we choose their unit normal to point to or outward of \( \partial_+ M
  \) and the curvature bounds
  \[ \mathcal{H}_{\gamma} (\partial_+ M) \geqslant \kappa - 1, \text{ }
     \mathcal{H}_{\gamma} (\partial_- M) \leqslant \kappa - 1 \]
  hold along the boundaries, then \( (M, g) \) is isometric to
  \[ ([t_1, t_2] \times \mathbb{T}^{n - 1}, g = \mathrm{d} t^2 + e^{2 t} 
     \bar{h})  \]
  for some flat metric \( \bar{h} \) and when \( \gamma > 0 \), \( u \) is a
  positive constant multiple of \( e^{t / (2 - \gamma)} \).
\end{theorem}

\begin{remark}
  Considering the works of Brendle-Wang {\cite{brendle-dimension-2026}},
  Bi-Zhu {\cite{bi-positive-2026}} on positive mass theorem and Geroch
  conjecture in arbitrary dimension and that Theorem \ref{cs} used warped \(
  \mu \)-bubbles, we expect an extension of Theorem \ref{spectral pmt} to
  arbitrary dimensions.
\end{remark}

For the asymptotically hyperbolic manifold with the given asymptotics
\eqref{metric decay} and \eqref{u decay}, the strategy is to construct a
constant spectral mean curvature foliation near infinity. By relating the
spectral mass with the spectral mean curvature of the leaves, we provide an
alternative proof of the positivity of the spectral mass by applying the
compact toroidal band rigidity Theorem \ref{cs}. The leafwise spectral mean
curvatures satisfy some ordinary differential inequality and we can conclude
that the difference between the spectral mean curvature of every leaf and \(
\kappa - 1 \) vanishes under the zero-mass assumption. Again, we invoke the
rigidity statement of Theorem \ref{cs} to finish the proof for the zero-mass
rigidity of Theorem \ref{spectral pmt}.

The strategy of constructing a foliation originates from Ye's work
{\cite{ye-foliation-1991}} on local construction of constant mean curvature
foliation around a point. It has also been used successfully for the
construction of the constant mean curvature foliation in asymptotically flat
manifolds {\cite{ye-foliation-1996}} and asymptotically hyperbolic manifolds
{\cite{neves-existence-2009}}. However, the existence of the constant mean
curvature foliation is dependent on a local condition on the scalar curvature
or the positivity of the mass. See also {\cite{ye-foliation-1991}} for a
similar constraint on the existence of a local foliation. It is a crucial
observation that the existence of constant spectral mean curvature foliation
in the asymptotically hyperbolic manifolds with a toroidal end does not
require such a condition.

The article is organized as follows:

In Section \ref{sec bubble}, we review some basics of the warped \( \mu
\)-bubble and the stability operator of the warped \( \mu \)-bubble.

In Section \ref{sec foliation}, we prove the positive mass theorem by
constructing a constant spectral mean curvature foliation near the infinity
and use the foliation as a main device to prove Theorem \ref{spectral pmt}.

\

\text{{\bfseries{Acknowledgments}}} Yimin Chen is supported by NSFC grant No.
12601092.

\

\text{{\bfseries{AI-use disclosure}}}. The authors used ChatGPT to construct
a constant spectral mean curvature foliation in the asymptotic end during the
first author's visit to Hainan University. The authors also used the Copilot
Chat feature of the VS Code editor for grammar and spelling corrections.

\section{weighted \( \mu \)-bubbles}\label{sec bubble}

In this section, we recall some basics of warped \( \mu \)-bubbles and their
stability. \ Much of the material in this section can be found in
{\cite{antonelli-spectral-2024}}, {\cite{chai-band-2026}},
{\cite{chai-rigidity-2026}}.

\subsection{Warped \( \mu \)-bubble in bands}\label{sec warped bubble}

Let \( \Omega \) be a Caccioppoli set which contains a neighborhood of \(
\partial_- M \) and disjoint from \( \partial_+ M \), a positive function \( u
\) and a Lipschitz function \( h \in C^{0, 1} (\bar{M}) \), we define
\begin{equation}
  E (\Omega) = \int_{\partial \Omega \cap \mathrm{int} M} u^{\gamma}
  \mathrm{d} \mathcal{H}^{n - 1} - \int_{\Omega} hu^{\gamma} \mathrm{d}
  \mathcal{H}^n . \label{eq E}
\end{equation}
Let \( \Omega \) be a Caccioppoli set and \( \Sigma \) be a connected
component of \( \partial \Omega \cap \mathrm{int} M \). Let \( \Sigma_t \) be
a variation of \( \Sigma \) with the variation vector field given by \( Y \),
\( \nu \) be the normal vector of \( \Sigma \) pointing to \( \partial_+ M \),
and \( \Omega_t \) be the Caccioppoli set enclosed by \( \partial \Omega
\setminus \Sigma \) and \( \Sigma_t \), then
\begin{equation}
  \tfrac{\mathrm{d}}{\mathrm{d} t} E (\Omega_t) |_{t = 0} = \int_{\Sigma} (H +
  \gamma u^{- 1} u_{\nu} - h) \langle Y, \nu \rangle u^{\gamma} \mathrm{d}
  \mathcal{H}^{n - 1} . \label{eq first var}
\end{equation}
We say that \( \Omega \) is a \text{{\itshape{warped \( h \)-bubble}}} if \(
\Omega \) is a critical point of \( E \), in particular \eqref{eq first var}
vanishes for all \( Y \). If \( \Omega \) is a minimizer of \( E \), we call
\( \Omega \) a minimizing \( h \)-bubble. We say \( \Sigma \) a
\text{{\itshape{warped \( h \)-hypersurface}}} if \( H + \gamma u^{- 1}
u_{\nu} = h \) along \( \Sigma \). If \( h = 0 \) along \( \Sigma \), we say
that \( \Sigma \) is a \text{{\itshape{warped or weighted minimal
hypersurface}}}. The terminology of warped \( h \)-hypersurface and warped
minimal hypersurface is just for convenience.

It follows that given a critical point of \( E \), we have the second
variation
\[ \tfrac{\mathrm{d}^2}{\mathrm{d} t^2} E (\Omega_t) |_{t = 0} = \int_{\Sigma}
   u^{\gamma} \phi L_{\Sigma} \phi, \label{eq second var} \]
where \( \Sigma \), \( \Sigma_t \), \( \Omega_t \) and \( L_{\Sigma} \) are
given as above, where \( L_{\Sigma} \) is the linearization or the first
variation of \( H + \gamma u^{- 1} u_{\nu} - h \). The calculation of \(
L_{\Sigma} \) is well known and below is a summary for the case when \( h \)
is a constant.

Let
\[ F_s : \Sigma := \partial \Omega \longrightarrow M \]
be a smooth family of embeddings with \( F_0 (\Sigma) = \Sigma \). Write the
deformation vector field as \( X = \frac{\partial F_s}{\partial s} |_{s = 0} =
f \nu + Y \), \( Y \in T \Sigma \). Set
\begin{equation}
  w = \log u. \label{w}
\end{equation}
By a direct calculation,
\begin{align}
\delta_X \mathcal{H}_{\gamma} = & - \Delta_{\Sigma} f - \gamma \langle
\nabla_{\Sigma} w, \nabla_{\Sigma} f \rangle \\
& \quad - (|A|^2 +\ensuremath{\operatorname{Ric}}_g (\nu, \nu) - \gamma
\nabla^2 w (\nu, \nu)) f + Y (\mathcal{H}_{\gamma}) . \label{variation with
tangential}
\end{align}
Define the Jacobi operator
\begin{align}
L_{\Sigma} f = & - \Delta_{\Sigma} f - \gamma \langle \nabla_{\Sigma} w,
\nabla_{\Sigma} f \rangle \\
& \quad - (|A|^2 + \mathrm{Ric} (\nu, \nu) - \gamma \nabla^2 w (\nu, \nu))
f. \label{J}
\end{align}
\begin{definition}
  \label{def stable warp bdry} We say that a warped \( h \)-hypersurface \(
  \Sigma \) is stable if there exists a positive function \( \phi \) such that
  \( L_{\Sigma} \phi \geqslant 0 \).
\end{definition}

The Laplacian decomposition gives
\[ \frac{\Delta_g u}{u} = \nabla^2 w (\nu, \nu) + \Delta_{\Sigma} w + Hw_{\nu}
   + | \nabla_{\Sigma} w|^2 + w_{\nu}^2 \]
Substituting this into \eqref{J}, we see
\[ L_{\Sigma} f = - \Delta_{\Sigma} f - \gamma \langle \nabla_{\Sigma} w,
   \nabla_{\Sigma} f \rangle - \gamma f u^{- 1} \Delta_{\Sigma} u - Z f \]
where
\begin{equation}
  Z = - \gamma \frac{\Delta_g u}{u} + |A|^2 +\ensuremath{\operatorname{Ric}}_g
  (\nu, \nu) + \gamma Hw_{\nu} + \gamma w_{\nu}^2 . \label{Z}
\end{equation}
The identity
\[ - \Delta_{\Sigma} f - \gamma \langle \nabla_{\Sigma} w, \nabla_{\Sigma} f
   \rangle = - u^{- \gamma} \mathrm{div}_{\Sigma} (u^{\gamma} \nabla_{\Sigma}
   f), \]
and integration by parts shows that
\begin{align}
Q (f, f) : = & \int_{\Sigma} ( | \nabla_{\Sigma} f|^2 - (|A|^2
+\ensuremath{\operatorname{Ric}}_g (\nu, \nu)  - \gamma \nabla^2 w (\nu,
\nu)) f^2) u^{\gamma} \label{Q} \\
= & \int_{\Sigma} (| \nabla_{\Sigma} f|^2 - (\gamma u^{- 1} \Delta_{\Sigma}
u + Z) f^2) u^{\gamma} . \label{Q in Z}
\end{align}
This implies that the Jacobi operator is \( L_{\Sigma} \) self-adjoint with
respect to the inner product \( \langle f_1, f_2 \rangle = \int_{\Sigma} f_1
f_2 u^{\gamma} \). So all eigenvalues of \( L_{\Sigma} \) are real.

\subsection{Rewrite of \( Z \)}

Now we rewrite \( Z \). By Schoen-Yau's rewrite or the Gauss equation (see
{\cite{schoen-proof-1979}}),
\[ |A|^2 +\ensuremath{\operatorname{Ric}}_g (\nu, \nu) = \tfrac{1}{2} (R_g -
   R_{\Sigma} + H^2 + |A|^2) . \]
Using
\[ |A|^2 = |A^0 |^2 + \tfrac{H^2}{n - 1}, \]
we obtain
\[ \begin{aligned}
     Z = & - \tfrac{1}{2} R_{\Sigma} + \left( - \gamma u^{- 1} \Delta_g u +
     \tfrac{1}{2} R_g  \right) + \tfrac{1}{2} |A^0 |^2\\
     & \quad + \tfrac{n}{2 (n - 1)} H^2 + \gamma Hw_{\nu} + \gamma w_{\nu}^2
     . \label{H terms in Z}
   \end{aligned} \]
Here \( A^0 \) denotes the traceless second fundamental form. Set \( \theta =
H + \gamma u^{- 1} u_{\nu} - (\kappa - 1) \). By a direct calculation,
\begin{equation}
  Z = W + \tfrac{n}{2 (n - 1)} \theta^2 + \tfrac{1}{n - 1} (n (\kappa - 1) -
  \gamma w_{\nu}) \theta, \label{Z W}
\end{equation}
where
\[ \begin{aligned}
     W = & - \tfrac{1}{2} R_{\Sigma} + \left( - \gamma u^{- 1} \Delta_g u +
     \tfrac{1}{2} R_g + \tfrac{1}{2} \kappa (\kappa - 1) \right) +
     \tfrac{1}{2} |A^0 |^2 \label{W}\\
     & \quad + (1 - \tfrac{n - 2}{2 (n - 1)} \gamma) \gamma \left( w_{\nu} -
     \tfrac{1}{2 - \gamma} \right)^2 .
   \end{aligned} \]
\begin{remark}
  \label{W lower}It is important to note that \( W \) is at least \( -
  \tfrac{1}{2} R_{\Sigma} \) when \eqref{spectral scalar bound} holds.
\end{remark}

Using \( W \), the operator \( L_{\Sigma} \) can be written as
\begin{align}
L_{\Sigma} f = & - \Delta_{\Sigma } f - \gamma \langle \nabla_{\Sigma} w,
\nabla_{\Sigma} f \rangle - \gamma \tfrac{\Delta_{\Sigma} u}{u} f - W  f
\label{theta change} \\
& \quad - (\tfrac{n}{2 (n - 1)} \theta^2 + \tfrac{1}{n - 1} (n (\kappa - 1)
- \gamma w_{\nu }) \theta) f  \\
= : & \tilde{L}_{\Sigma} f - (\tfrac{n}{2 (n - 1)} \theta^2 + \tfrac{1}{n -
1} (n (\kappa - 1) - \gamma w_{\nu }) \theta) f  . \label{theta change in
modified laplacian 1}
\end{align}
We handle now the following weighted integral
\begin{equation}
  I (f) := \int_{\Sigma} u^{\gamma} (- \Delta_{\Sigma} f - \gamma \langle
  \nabla_{\Sigma} w, \nabla_{\Sigma} f \rangle - \gamma \tfrac{\Delta_{\Sigma}
  u}{u} f) f \label{I} .
\end{equation}
Set
\[ \psi = u^{\gamma / 2} f. \]
Substitution into \eqref{I} and integrating the term \( \Delta_{\Sigma} w \)
by parts yields
\[ I = \int_{\Sigma} (| \nabla_{\Sigma} \psi |^2 + \gamma \psi \langle
   \nabla_{\Sigma} w, \nabla_{\Sigma} \psi \rangle + \left(
   \tfrac{\gamma^2}{4} - \gamma \right) \psi^2 | \nabla_{\Sigma} w|^2) \]
Using the completion of squares,
\[ \begin{aligned}
     & \gamma \psi \langle \nabla_{\Sigma} w, \nabla_{\Sigma} \psi \rangle +
     \left( \tfrac{\gamma^2}{4} - \gamma \right) \psi^2 | \nabla_{\Sigma}
     w|^2\\
     & \qquad = \tfrac{\gamma}{4 - \gamma} | \nabla_{\Sigma} \psi |^2 -
     \gamma (1 - \tfrac{\gamma}{4})  \left| \psi \nabla_{\Sigma} w -
     \tfrac{2}{4 - \gamma} \nabla_{\Sigma} \psi \right|^2,
   \end{aligned} \]
we see
\begin{equation}
  I = \tfrac{4}{4 - \gamma} \int_{\Sigma} | \nabla_{\Sigma} \psi |^2 - \gamma
  (1 - \tfrac{\gamma}{4}) \int_{\Sigma} | \psi \nabla_{\Sigma} w - \tfrac{2}{4
  - \gamma} \nabla_{\Sigma} \psi |^2 . \label{I after}
\end{equation}

\subsection{An eigenvalue estimate}

\begin{proposition}
  \label{sign}Under the assumptions of Theorem \ref{spectral pmt}, for an \( r
  \)-level set or a graph over the torus in the asymptotic end, the first
  eigenvalue of \( \tilde{L} \) is non-positive.
\end{proposition}

\begin{proof}
  We argue by contradiction and assume that the first eigenvalue of \(
  \tilde{L} \) is positive. Then \ \( 0 < \int_{\Sigma} u^{\gamma} f
  \tilde{L}_{\Sigma} f \) for any nonzero \( f \). Moreover,
\begin{align}
0 < & \int_{\Sigma} u^{\gamma} f \tilde{L}_{\Sigma} f \\
= & \int_{\Sigma} (- \Delta_{\Sigma } f - \gamma \langle \nabla_{\Sigma}
w, \nabla_{\Sigma_r} f \rangle - \gamma \tfrac{\Delta_{\Sigma} u}{u} f - W
f ) f u^{\gamma} \\
= & I (f) - \int_{\Sigma} W f^2 u^{\gamma} .
\end{align}
  Using the assumptions of Theorem \ref{spectral pmt}, \( W \geqslant -
  \tfrac{1}{2} R_{\Sigma} \), see Remark \ref{W lower}; and setting \( f
  u^{\gamma / 2} = \psi \) and using \eqref{I after}, we see
  \begin{equation}
    \int_{\Sigma} (\tfrac{4}{4 - \gamma} | \nabla_{\Sigma} \psi |^2 +
    \tfrac{1}{2} R_{\Sigma} \psi^2) > 0. \label{spectral along hypersurface}
  \end{equation}
  When \( n = 3 \), taking \( \psi \equiv 1 \) along \( \Sigma \) is in
  contradiction with the Gauss-Bonnet theorem and \( \Sigma \) is
  topologically a torus. When \( 3 < n \leqslant 7 \), \ we proceed as
  follows. Let \( v > 0 \) be the first eigenfunction of the operator \( -
  \tfrac{4}{4 - \gamma} \Delta_{\Sigma} + \tfrac{1}{2} R_{\Sigma} \). The
  positivity \eqref{spectral along hypersurface} implies that
  \[ - \tfrac{4}{4 - \gamma} \Delta_{\Sigma} v + \tfrac{1}{2} R_{\Sigma} v >
     0. \]
  Let \( \alpha \) be a constant given by \( 4 (n - 2) \alpha / (n - 3) = 8 /
  (4 - \gamma) \). Since \( 0 < \alpha < 1 \), we see that the conformal
  metric \( \hat{g} = (v^{\alpha})^{\tfrac{4}{n - 3}} g|_{\Sigma} \) is of
  positive scalar curvature on \( \Sigma \). Indeed,
\begin{align}
(v^{\alpha})^{\tfrac{n + 1}{n - 3}} R_{\Sigma} (\hat{g}) & = v^{\alpha}
R_{\Sigma} - \tfrac{4 (n - 2)}{n - 3} \Delta_{\Sigma} v^{\alpha}
\\
& = v^{\alpha} (R_{\Sigma} - \tfrac{4 (n - 2)}{n - 3} \alpha v^{- 1}
\Delta_{\Sigma} v - \tfrac{4 (n - 2)}{n - 3} \alpha (\alpha - 1) |
\nabla_{\Sigma} \log v|^2) \\
& = v^{\alpha} (R_{\Sigma} - \tfrac{8}{4 - \gamma} v^{- 1}
\Delta_{\Sigma} v - \tfrac{4 (n - 2)}{n - 3} \alpha (\alpha - 1) |
\nabla_{\Sigma} \log v|^2) \\
& > 0.
\end{align}
  However, the existence of a positive scalar curvature metric is in
  contradiction with the resolution of the Geroch conjecture (see
  {\cite{schoen-existence-1979}}, {\cite{gromov-spin-1980}}). Thus, the first
  eigenvalue of \( \tilde{L} \) is non-positive.
\end{proof}

\begin{remark}
  Proposition \ref{sign} is an adaptation of an argument used by Chai-Sun
  {\cite[Lemma 4.4]{chai-band-2026}} and is in fact an important ingredient of
  Theorem \ref{cs}.
\end{remark}

\section{A constant spectral mean curvature foliation}\label{sec foliation}

In this section, we construct a foliation of constant spectral mean curvature
in the asymptotic end and relate the spectral mean curvatures of the leaves
with the energy.

\subsection{Preliminary asymptotics}

We derive some preliminary asymptotics of the metric and the mean curvature of
the \( r \)-level sets, see {\cite{chai-spectral-2026}},
{\cite{alaee-positive-2022}}. It follows from \eqref{metric decay} that
\begin{align}
g^{r r} & = 1 + o (e^{- \kappa r}), \label{inverse r r decay} \\
g^{ri} & = o (e^{- (\kappa + 1) r}), \\
g^{ij} & = e^{- 2 r}  \bar{h}^{ij} - e^{- (\kappa + 2) r} m^{ij} + o (e^{-
(\kappa + 2) r}) \label{inverse i j decay}
\end{align}
where \( m^{i j} = \bar{h}^{i k} m_{k l} \bar{h}^{l j} \). The Christoffel
symbol is
\[ \Gamma^r_{ij} = \tfrac{1}{2} g^{rr} (\partial_i g_{jr} + \partial_j g_{ir}
   - \partial_r g_{ij}) + \tfrac{1}{2} g^{rk} (\partial_i g_{jk} + \partial_j
   g_{ik} - \partial_k g_{ij}) . \]
All terms except the radial derivative contribute only \( o (e^{(- \kappa + 2)
r}) \). Hence
\begin{align}
\Gamma^r_{ij} = & - \tfrac{1}{2} \partial_r g_{ij} + o (e^{(- \kappa + 2)
r}) \\
= & - e^{2 r} \bar{h}_{i j} + \tfrac{\kappa - 2}{2} e^{(- \kappa + 2) r}
m_{ij} + o (e^{(- \kappa + 2) r}) . \label{christ i j r}
\end{align}
The mean curvature of an \( r \)-level set is given by
\[ H = - (g^{r r})^{- \tfrac{1}{2}} \sigma^{i j} \Gamma^r_{ij}, \]
where \( \sigma^{i j} \) is the inverse of the induced metric. The inverse
metric \( \sigma^{i j} \) has a similar form of asymptotics as in
\eqref{inverse i j decay}, that is,
\begin{equation}
  \sigma^{i j} = e^{- 2 r}  \bar{h}^{ij} - e^{- (\kappa + 2) r} m^{ij} + o
  (e^{- (\kappa + 2) r}) \label{inverse i j decay induced}
\end{equation}
Hence from \eqref{inverse r r decay}, \ \eqref{inverse i j decay induced} and
\eqref{christ i j r}, we see
\[ \begin{aligned}
     H = & - (1 + o (e^{- \kappa r}))  (e^{- 2 r}  \bar{h}^{i j} - e^{-
     (\kappa + 2) r} m^{ij} + o (e^{- (\kappa + 2) r}))\\
     & \quad \cdot \left( - e^{2 r}  \bar{h}_{ij} + \tfrac{\kappa - 2}{2}
     e^{(2 - \kappa) r} m_{ij} + o (e^{(2 - \kappa) r}) \right)\\
     = & n - 1 - \tfrac{\kappa}{2} e^{- \kappa r} \mathrm{tr}_{\bar{h}} m + o
     (e^{- \kappa r}) .
   \end{aligned} \]
Since \( \nu = (g^{r r})^{- \tfrac{1}{2}} (g^{rr} \partial_r + g^{ri}
\partial_i)  \),
\begin{equation}
  \nu = (1 + o (e^{- \kappa r})) \partial_r + \sum_i o (e^{- (\kappa + 1) r})
  \partial_i . \label{nu decay}
\end{equation}
The tangential contribution of \( \nu \) is of higher order,
\[ \begin{aligned}
     \tfrac{u_{\nu}}{u} & = (1 + o (e^{- \kappa r}))  \left( \tfrac{1}{2 -
     \gamma} - \kappa e^{- \kappa r} \zeta + o (e^{- \kappa r}) \right)\\
     & = \tfrac{1}{2 - \gamma} - \kappa \zeta e^{- \kappa r} + o (e^{- \kappa
     r})
   \end{aligned} \]
by \eqref{inverse r r decay} and \eqref{nu decay}. Consequently,
\begin{equation}
  \theta = - \kappa (\tfrac{1}{2} \mathrm{tr}_{\bar{h}} m + \gamma \zeta) e^{-
  \kappa r} + o (e^{- \kappa r}) . \label{smc canonical leaf}
\end{equation}

\subsection{Graphical perturbations and asymptotics}

For any sufficiently large \( r \geqslant r_0 \) and function \( \phi \in
C^{2, \alpha} (\mathbb{T}^{n - 1}) \), we set
\[ \Sigma_{r, \phi} = \{(r + \phi (x), x) \in [r_0, \infty) : \text{ } x \in
   \mathbb{T}^{n - 1} \}, \text{ } \Sigma_r = \Sigma_{r, 0} . \]
Let \( \theta_{r, \phi} \) be the difference of the spectral mean curvature of
the hypersurface \( \Sigma_{r, \phi} \) with \( \kappa - 1 \). Set \( \theta_r
= \theta_{r, 0} \). We require that \( \phi \) satisfies certain decay
\begin{equation}
  \| \phi \|_{C^{2, \alpha} (\mathbb{T}^{n - 1})} = O (e^{(- \kappa + 2) r}),
  \label{phi decay}
\end{equation}
where \( \alpha \in (0, 1) \). For brevity, the notation \( \phi = O_{2,
\alpha} (e^{(- \kappa + 2) r}) \) is also used to signify \eqref{phi decay}.

\begin{proposition}
  \label{pp graphical smc}Assume that \( \phi \) satisfies \eqref{phi decay}
  for some \( \alpha \in (0, 1) \). Then
  \begin{equation}
    \theta_{r, \phi} = - e^{- 2 r} \Delta_{\bar{h}} \phi - \kappa e^{- \kappa
    r}  (\tfrac{1}{2} \mathrm{tr}_{\bar{h}} m + \gamma \zeta) + o (e^{- \kappa
    r}) . \label{graphical smc}
  \end{equation}
  Here the remainder term depends on the decay rate \ \eqref{metric decay} of
  the metric, the decay rate \eqref{u decay} of \( u \) and on the norm \( \|
  \phi \|_{C^{2, \alpha} (\mathbb{T}^{n - 1})} \).
\end{proposition}

\begin{proof}
  For \( s \in [0, 1] \), define
  \[ \Sigma^s = \Sigma_{r, s \phi}  \]
  then \( \Sigma^s \) give rise to a family of differentiable embeddings into
  \( (M, g) \) and the variational vector field is
  \[ \partial_s = \phi \partial_r . \]
  Let \( \nu^s \) be the unit normal of \( \Sigma^s \), then the normal speed
  is \( f_s = g (\partial_s, \nu_s) \) and the tangential component of the
  variational vector field is \( X_s = \partial_s - f_s \nu_s \). We can check
  \begin{equation}
    f_s = \phi + o (e^{(- \kappa + 2) r}) \label{f phi diff}
  \end{equation}
  using \( \phi = O (e^{(- \kappa + 2) r}) \), where the term \( o (e^{(-
  \kappa + 2) r}) \) depends on \( \| \phi \|_{C^1} \). Also, \( X_s = o
  (e^{(- \kappa + 2) r}) \).
  
  By the first variation of the spectral mean curvature \eqref{variation with
  tangential},
  \[ \begin{aligned}
       & \theta_{r, \phi} - \theta_r\\
       = & \theta^1 - \theta^0\\
       = & - \Delta_{\Sigma_r} f_0 - \gamma \langle \nabla_{\Sigma_r} w,
       \nabla_{\Sigma_r} f_0 \rangle\\
       & \quad - (|A_r |^2 + \mathrm{Ric}_g (\nu_r, \nu_r) - \gamma \nabla^2
       w (\nu_r, \nu_r)) f_0 + X_r (\theta_r) + o (e^{(- \kappa + 2) r}),
     \end{aligned} \]
  where the remainder term \( o (e^{(- \kappa + 2) r}) \) is of the integral
  form. Because of the convergence to the reference, \( \phi = O_{2, \alpha}
  (e^{(- \kappa + 2) r}) \), so
  \[ |A_r |^2 + \mathrm{Ric}_g (\nu_r, \nu_r) - \gamma \nabla^2 w (\nu_r,
     \nu_r ) = O (e^{- \kappa r}), \]
  and
  \[ \Delta_{\Sigma_r} f _0 = e^{- 2 r} \Delta_{\bar{h}} \phi_0 + o (e^{-
     \kappa r}) . \]
  Considering \eqref{f phi diff}, we arrive
  \[ \theta_{r, \phi} - \theta_0 = - e^{- 2 r} \Delta_{\bar{h}} \phi + o (e^{-
     \kappa r}) . \]
  To keep track the remainder term, we see that \( o (e^{- \kappa r}) \)
  depends on \( \| \phi \|_{C^2} \). Since \eqref{smc canonical leaf}, this is
  our desired \eqref{graphical smc}.
\end{proof}

\subsection{Construction}

We have the following construction based on the implicit function theorem, see
{\cite{ye-foliation-1991}}. The construction here resembles more closely
{\cite{chai-scalar-2023}}.

\begin{proposition}
  \label{csmc}There exists a smooth family of functions \( \phi_r \)
  parameterized by the radial coordinate such that \( \{\Sigma_{r, \phi_r} \}
  \) foliates the asymptotic end and each leaf \( \Sigma_r \) has constant
  spectral mean curvature \( \theta (r) \).
\end{proposition}

\begin{proof}
  For each sufficiently large \( r \), for each \( \phi \in C^{2, \alpha}
  (\mathbb{T}^{n - 1}) \), we re-define \( \theta_{r, \phi} \) to be the
  spectral mean curvature of the graph
  \[ \Sigma_{r, \phi} : = \{(r + e^{(- \kappa + 2) r} \phi (x), x) : x \in
     \mathbb{T}^{n - 1} \} . \]
  By Proposition \ref{pp graphical smc},
  \begin{equation}
    \theta_{r, \phi} = (- \Delta_{\bar{h}} \phi - \kappa (\tfrac{1}{2}
    \mathrm{tr}_{\bar{h}} m + \gamma \zeta)) e^{- \kappa r} + o (e^{- \kappa
    r}) . \label{smc graphical with scale}
  \end{equation}
  For \( k = 0, 2 \), define the space \( C_0^{k, \alpha} (\mathbb{T}^{n - 1})
  \) to be the space of \( C^{k, \alpha} (\mathbb{T}^{n - 1}) \) functions
  with zero averages with respect to \( \bar{h} \). Since \( \bar{h} \) is of
  unit volume the average of a function is just the integral of that function.
  
  We define the following map \( F : C^{2, \alpha}_0 (\mathbb{T}^{n - 1}) \to
  C^{0, \alpha}_0 (\mathbb{T}^{n - 1}) \) via
\begin{align}
F (r, \phi) : = & e^{\kappa r} \left( \theta_{r, \phi} -
\int_{\mathbb{T}^{n - 1}} \theta_{r, \phi} \right) \\
= & (- \Delta_{\bar{h}} \phi - \mu + o (1)) - \int_{\mathbb{T}^{n - 1}} (-
\mu + o (1)) .
\end{align}
  Here, \( \mu = \kappa (\tfrac{1}{2} \ensuremath{\operatorname{tr}}_{\bar{h}}
  m + \gamma \zeta) \) is the spectral aspect function and the integral is
  taken with respect to the metric \( \bar{h} \) which is of unit volume. The
  Laplacian term is absent from the integral by the divergence theorem. Also,
  here the \( o (1) \) term is \( e^{\kappa r} o (e^{- \kappa r}) \) from
  \eqref{smc graphical with scale}. Define \( F (\infty, \phi) = \lim_{r \to
  \infty} F (r, \phi) \), then
  \[ F (\infty, \phi) = - \Delta_{\bar{h}} \phi - (\mu - \int_{\mathbb{T}^{n -
     1}} \mu) . \]
  Since \( \Delta_{\bar{h}} : C^{2, \alpha}_0 (\mathbb{T}^{n - 1}) \to C^{0,
  \alpha}_0 (\mathbb{T}^{n - 1}) \) is an isomorphism, there exists a unique
  \( \phi \in C^{2, \alpha}_0 (\mathbb{T}^{n - 1}) \) such that \( F (\infty,
  \phi) = 0 \). The leading order of \( D_{\phi} F (r, \phi) \) is the
  Laplacian, so by the implicit function theorem, for each \( r \), there
  exists a \( \phi_r \in C^{2, \alpha}_0 (\mathbb{T}^{n - 1}) \) such that \(
  F (r, \phi_r) = 0 \). That is, \( \Sigma_{r, \phi_r} \) is of constant
  spectral mean curvature. (Usually, the one-parameter functional \( F (r,
  \phi) \) is defined for a finite \( r \)-interval, we can achieve this by
  introducing a \( t \)-parameter \( e^r = t^{- 1} \)). By differentiating \(
  r + e^{(- \kappa + 2) r} \phi_r \) with respect to \( r \) and observing
  uniform estimates on \( \phi_r \), the \( \{\Sigma_{r, \phi_r} \} \) has
  positive speed, we see that \( \{\Sigma_{r, \phi_r} \} \) indeed form a
  foliation in the asymptotic end and each leaf is of constant spectral mean
  curvature.
\end{proof}

Now we can relate the spectral mean curvature of the leaf with the mass. In
fact, the relation is already clear from the expansion \eqref{graphical smc}.

\begin{corollary}
  The foliation constructed in Proposition \ref{csmc} satisfies
  \begin{equation}
    \lim_{r \to \infty} e^{\kappa r} \theta (r) = - E. \label{smc E relation}
  \end{equation}
\end{corollary}

\begin{proof}
  Integration of \eqref{graphical smc}, an application of the divergence
  theorem and then taking the limit finishes the proof.
\end{proof}

\subsection{Proof of the positive mass theorem}

Now we have all the ingredients for the proof of Theorem \ref{spectral pmt}.

\begin{proof}[Proof of Theorem \ref{spectral pmt}]
  Let \( \Sigma_r \) be the foliation of constant spectral mean curvature
  constructed in Proposition \ref{csmc} and \( M_r \) be the compact region
  bounded by the leaf \( \Sigma_r \) and \( \partial_- M \).
  
  We argue by contradiction and assume that \( E < 0 \). Then by \eqref{smc E
  relation}, for all sufficiently large \( r \), the spectral mean curvature
  of the leaf \( \Sigma_r \) is strictly larger than \( \kappa - 1 \). We pick
  \( r_1 \), and then \( M_{r_1} \) satisfies the assumptions of Theorem
  \ref{cs}. However, the conclusion of Theorem \ref{cs} shows that \( M_{r_1}
  \) is isometric to \( \mathrm{d} r^2 + e^{2 r} \bar{h} \) (\( r \) and \(
  \bar{h} \) might be different from \eqref{metric decay}, and we still use \(
  r \) and \( \bar{h} \) to avoid introducing more symbols) and \( u \) is a
  constant multiple of \( e^{r / (2 - \gamma)} \). In particular, the spectral
  mean curvature of \( \Sigma_{r_1} \) is \( \kappa - 1 \). This is a
  contradiction. Therefore, \( E \geqslant 0 \).
  
  Now we turn to the zero mass case \( E = 0 \). We write \( \theta (r) =
  \theta_{r, \phi_r} \). Using the first variation of \( \theta \),
  \[ \theta' (r) = - \Delta_{\Sigma_r} f_r - \gamma \langle \nabla_{\Sigma_r}
     w, \nabla_{\Sigma_r} f_r \rangle - (|A_r |^2
     +\ensuremath{\operatorname{Ric}}_g (\nu_r, \nu_r) - \gamma \nabla^2 w
     (\nu_r, \nu_r)) f_r . \]
  Here, \( f_r \) is the normal speed of the foliation. There is no tangential
  contribution as in \eqref{variation with tangential} since \( \theta (r) \)
  is constant along each \( \Sigma_r \). Using the rewrite in \eqref{theta
  change in modified laplacian 1},
\begin{align}
\theta' (r) = & L_{\Sigma_r} f_r \\
= : & \tilde{L}_{\Sigma_r} f - (\tfrac{n}{2 (n - 1)} \theta^2 +
\tfrac{1}{n - 1} (n (\kappa - 1) - \gamma w_{\nu_r}) \theta) f_r .
\label{theta change in modified laplacian}
\end{align}
  Let \( v_r > 0 \) be the first eigenfunction of \( \tilde{L}_{\Sigma_r} \)
  normalized to have its supremum being one and \( \lambda_1 (r) \) be the
  first eigenvalue, then \( \tilde{L}_{\Sigma_r} v_r = \lambda_1 (r) v_r \). \
  It was proved in Proposition \ref{sign} that \( \lambda_1 (r) \leqslant 0
  \).
  
  Multiply \eqref{theta change in modified laplacian} by \( v_r u^{\gamma} \)
  and integrate on \( \Sigma_r \) then
  \[ \theta' (r) \int_{\Sigma_r} v_r u^{\gamma} = \int_{\Sigma_r} v_r
     u^{\gamma} (\tilde{L}_{\Sigma_r} f_r - (\tfrac{n}{2 (n - 1)} \theta^2 +
     \tfrac{1}{n - 1} (n (\kappa - 1) - \gamma w_{\nu_r}) \theta) f_r) . \]
  As shown earlier, \( \int_{\Sigma_r} v_r u^{\gamma} \tilde{L}_{\Sigma_r} f_r
  = \int_{\Sigma_r} f_r u^{\gamma} \tilde{L}_{\Sigma_r} v_r \), so
  \[ \int_{\Sigma_r} v_r u^{\gamma} \tilde{L}_{\Sigma_r} f_r \leqslant 0. \]
  It then follows
  \begin{equation}
    \theta' (r) \int_{\Sigma_r} v_r u^{\gamma} \leqslant - \tfrac{1}{n - 1}
    \theta (r) \int_{\Sigma_r} f_r v_r u^{\gamma} (n (\kappa - 1) - \gamma
    w_{\nu_r}) . \label{ode}
  \end{equation}
  We fix a large \( r_0 \) and set
  \[ \Psi (r) = \tfrac{1}{n - 1} \int_{r_0}^r \frac{\int_{\Sigma_s} f_s v_s
     u^{\gamma} (n (\kappa - 1) - \gamma w_{\nu_s})}{\int_{\Sigma_s} v_s
     u^{\gamma}} \mathrm{d} s \]
  Solving \eqref{ode} leads to
  \[ \tfrac{\mathrm{d}}{\mathrm{d} r} (\theta (r) \exp \Psi (r)) \leqslant 0.
  \]
  Set \( \Theta (r) = \theta (r) e^{\kappa r} \) and
  \[ \Phi (r) = e^{- \kappa r + \Psi (r)} . \]
  Now we investigate the asymptotics of \( \Phi (r) \). In particular, we note
  that
  \[ \tfrac{1}{n - 1} (n (\kappa - 1) - \gamma w_{\nu_r}) = \kappa + o (e^{(-
     \kappa + 2) r}) . \]
  Then it is not difficult to see that \( \Phi (r) = C + o (1) \) for some
  constant \( C \). Without loss of generality, we can set \( C = 1 \). Hence,
  \[ \Theta (r) \geqslant \tfrac{1}{\Phi (r)} \Theta (\infty) \Phi (\infty),
  \]
  where \( \Theta (\infty) = \lim_{r \to \infty} \Theta (r) \) and \( \Phi
  (\infty) = \lim_{r \to \infty} \Phi (r) \). Using \eqref{smc E relation} and
  the zero mass assumption, \( \Theta (\infty) = - E = 0 \). Therefore, \(
  \Theta (r) \geqslant 0 \) for each \( r \) sufficiently large. That is, \(
  H_r + \gamma u^{- 1} u_{\nu_r} \geqslant \kappa - 1 \).
  
  Applying Theorem \ref{cs} on the region \( M_r \) bounded by \( \partial_- M
  \) and \( \Sigma_r \) would force \( M_r \) to be isometric to the metric \(
  \mathrm{d} r^2 + e^{2 r} \bar{h} \) and \( u \) to be a constant multiple of
  \( e^{r / (2 - \gamma)} \). And since \( r \) is arbitrary and measures
  distance from the inner boundary \( \partial M \), we conclude that \( (M,
  g) \) is isometric to \( \mathrm{d} r^2 + e^{2 r} \bar{h} \) and \( u \) to
  be a constant multiple of \( e^{r / (2 - \gamma)} \). Considering the
  asymptotics \eqref{u decay} of \( u \), \( u = e^{r / (2 - \gamma)} \). This
  concludes the proof of the rigidity.
\end{proof}

\bibliographystyle{alpha}
\bibliography{spectral-pmt-3-7}

\end{document}